\documentclass[10pt]{amsart}
\usepackage[letterpaper,margin=1.5in]{geometry}
\usepackage{amssymb,mathtools,needspace,etoolbox}
\usepackage[hidelinks]{hyperref}
\usepackage[english]{babel}
\hypersetup{pdftitle={Computing freezing potentials from prescribed ergodic measures},pdfauthor={C. Evans Hedges}}
\makeatletter
\patchcmd{\@setauthors}{\centering\footnotesize}{\centering\normalsize}{}{}
\patchcmd{\@setauthors}{\MakeUppercase{\authors}}{\authors}{}{}
\makeatother

\newcommand{\R}{\mathbb R}
\newcommand{\N}{\mathbb N}

\newcommand{\Max}{\operatorname{Max}}
\newcommand{\Eq}{\operatorname{Eq}}
\newcommand{\norm}[1]{\left\|#1\right\|_\infty}
\numberwithin{equation}{section}
\newtheorem{theorem}{Theorem}[section]
\newtheorem{lemma}[theorem]{Lemma}
\newtheorem{corollary}[theorem]{Corollary}
\newtheorem{mainresult}{Theorem}

\newtheorem*{pointwisestatement}{Theorem~\ref{pointwise-freezing}}
\newtheorem*{mapstatement}{Theorem~\ref{measure-selection}}
\theoremstyle{remark}
\newtheorem{remark}[theorem]{Remark}
\title[Computing freezing potentials]{Computing freezing potentials from prescribed ergodic measures}
\author[C. Evans Hedges]{C. Evans Hedges\\{\small Independent Researcher}}
\date{December 14, 2026}

\begin{document}
\begin{abstract}
Given an ergodic measure $\mu$ and its entropy, we compute a continuous
potential for which the measure is the unique equilibrium state at every
inverse temperature $\beta\geq1$. We can choose this potential as a
computable continuous function of the pair $(\mu,h(\mu))$, where the
space of potentials carries the uniform norm. We consider continuous
actions of countably infinite discrete amenable groups on compact metric
spaces with bounded upper semicontinuous entropy. We assume that, given a
basic potential, we can compute its norm and approximate its pressure
from above. Overt choice gives a freezing potential by a search through
open balls. 
\end{abstract}
\maketitle

\section{Introduction}

Given an ergodic measure $\mu$, how do we find a continuous potential
$f$ for which $\mu$ is the unique equilibrium state? In \cite[Corollary~3]{hedges2024freezing} we showed that under the
hypotheses below such a potential always exists. Here we show how
to compute one from $\mu$ and its entropy, and how to make this
choice a computable continuous function of the pair $(\mu,h(\mu))$.

\subsection{Equilibrium states and freezing}

Throughout the paper we let $T=(T_g)_{g\in G}$ be a continuous
action by homeomorphisms of a countably infinite discrete amenable
group on a nonempty compact metric space $X$. We denote by $K=M_T(X)$
the set of invariant Borel probability measures with the weak-$*$
topology and by $M_{\mathrm{erg}}(X)$ the set of ergodic measures.
We assume that the entropy map $h:K\to[0,H]$ is bounded and upper
semicontinuous.

We call a continuous real-valued function $f\in C(X)$ a
\textbf{potential}. By the variational principle
\cite{moulin_pinchon1982}, its pressure is
\[
P(f)=\sup_{\nu\in K}\left(h(\nu)+\int f\,d\nu\right).
\]
We let $\Eq(f)$ denote the collection of \textbf{equilibrium states}
for $f$, i.e., the measures attaining this supremum.

Since entropy is upper semicontinuous, every potential has an
equilibrium state. On the other hand, given an ergodic measure,
we can choose a potential for which it is the unique equilibrium
state \cite[Theorem~1]{phelps2002}. More generally, the collections
$\Eq(f)$ are precisely the nonempty closed faces of $K$ on which
entropy is continuous \cite[Propositions~2.1 and~3.9]{israel_phelps1984}.
These include the closed convex hull of any nonempty collection
of ergodic measures which is closed in $K$ \cite[Theorem~5]{jenkinson2006}.

For a given inverse temperature $\beta>0$, we consider the
equilibrium states of $\beta f$. As we lower the temperature, we
give more weight to the integral of $f$ relative to entropy.
Chazottes and Hochman \cite{chazottes_hochman2010} showed that
even when $\beta f$ has a unique equilibrium state for each
$\beta>0$, these measures need not converge as $\beta\to\infty$.
When $\Eq(\beta f)$ is the same for all sufficiently large $\beta$,
we say that $f$ \textbf{freezes} on this collection of measures.%
\footnote{The pressure function $\beta\mapsto P(\beta f)$ may be
nondifferentiable at infinitely many inverse temperatures before
freezing \cite{kucherenko_quas_wolf2021}. For results on prescribing
the pressure function itself, see \cite{kucherenko_quas2022}.}

Given a subshift $Y$ of a full shift, can we find a potential on
the full shift which freezes on precisely the measures of maximal
entropy on $Y$? In Hofbauer's example
\cite{hofbauer1977}, $Y$ consists of a single fixed point. For
certain Hofbauer potentials, Ishaq \cite[Theorem~3.1]{ishaq2026}
describes the frozen states in terms of the maximal-entropy
components of a subshift of finite type.
Motivated by the study of quasicrystals, Bruin and Leplaideur
\cite{bruin_leplaideur2013,bruin_leplaideur2015} considered this
question for the Thue--Morse and Fibonacci subshifts. For a proof
in the Thue--Morse case, see \cite[Theorem~1]{bedaride_etal2025}.

Markley and Paul \cite{markley_paul1982} showed that the measures
of maximal entropy on $Y$ can be realized as the equilibrium states
of a potential on the full shift at a single temperature.
For subsystems of positive entropy, see also the work of Kucherenko
and Thompson
\cite{kucherenko_thompson2020,kucherenko_thompson2021} on suspension
flows.

Chazottes, Kucherenko, and Quas
\cite[Theorem~A]{chazottes_kucherenko_quas2025} answered the freezing
question affirmatively for every proper subshift $Y$ of a full
$\mathbb Z^d$-shift over a finite alphabet, including subshifts of
zero entropy. They give an explicit potential $f$ and a $\beta_c>0$
such that for $\beta>\beta_c$ the equilibrium states of $\beta f$
are precisely the measures of maximal entropy on $Y$, while for
$\beta<\beta_c$ every equilibrium state gives $Y$ measure zero.%
\footnote{On the full shift, a summability condition on the variations
of $f$ rules out a freezing phase transition
\cite[Theorem~B]{chazottes_kucherenko_quas2025}. For related results
on the modulus of continuity of $f$, see
\cite[Theorems~C and~E]{jiang_li_sun2026}.}

Suppose now that we want to freeze on a single ergodic measure
$\mu$. Why not take $Y$ to be the support of $\mu$? The measure
$\mu$ need not maximize entropy on its support, and even if it
does, it need not be the only measure to do so.

For a continuous map with finite positive topological entropy and
upper semicontinuous entropy map, Buzzi, Kloeckner, and Leplaideur
\cite[Theorem~4.4]{buzzi_kloeckner_leplaideur2023} showed that we
can freeze uniquely on any given ergodic measure of zero entropy.
What if $h(\mu)>0$?

In \cite[Theorem~1]{hedges2024freezing} we asked more generally
which collections of equilibrium states can be obtained as freezing
collections. Suppose $F=\Eq(a)$ for some $a\in C(X)$. We showed
that in our setting there is a potential $f$ such that
$\Eq(\beta f)=F$ for every $\beta\geq1$ if and only if entropy is
constant on $F$. In particular, for $F=\{\mu\}$ there is no
restriction on the entropy of the measure.

\subsection{Computing a freezing potential}

The problem of computing the unique equilibrium state of a given
potential is studied in \cite{binder_etal2025,binder_etal2025equilibrium}.
Here we ask the inverse question. Given $\mu$ and its entropy, how
can we compute a potential $f$ which \textbf{freezes on $\{\mu\}$
from inverse temperature one}, i.e., for which
$\Eq(\beta f)=\{\mu\}$ for every $\beta\geq1$? We do not require
that $\beta=1$ be the critical inverse temperature.

We fix an effectively enumerated dense rational vector space of
\textbf{basic potentials} in $C(X)$ as in
Section~\ref{computability-section}. We assume that their norms are
computable and their pressures are uniformly computable from above.
That is, given a basic potential $a$, we can produce rational upper
bounds decreasing to $P(a)$, with no prescribed rate of convergence.
For example, on a $\mathbb Z^d$-subshift with decidable language we
may take rational-valued locally constant functions
\cite{hedges_pavlov2025}. We note that even for $d=1$, the
topological entropy $P(0)$ need not be computable
\cite[Corollary~24]{hertling_spandl2008}.

We first show that, given oracles for $h(\mu)$ and for the integrals
of basic potentials against $\mu$, we can approximate $f$ to any
prescribed accuracy in the uniform norm. In particular, a computable
ergodic measure with computable entropy has a computable freezing
potential.

\newcommand{\pointwiseFreezingStatement}{%
From oracles for an ergodic measure $\mu$ and its entropy, one can
compute a potential $f$ such that $\int f\,d\mu=0$ and
$\Eq(\beta f)=\{\mu\}$ for every $\beta\geq1$.}
\begin{mainresult}\label{pointwise-freezing}
\pointwiseFreezingStatement
\end{mainresult}

Suppose now that we are given two oracles for the same measure and
its entropy. The rational approximations they supply may differ,
and so the algorithm in the proof of Theorem~\ref{pointwise-freezing}
may give us two different freezing potentials. Can we make the
choice of potential depend only on the pair $(\mu,h(\mu))$?

To state our second result, we consider the graph of entropy over
the ergodic measures,
\[
\Gamma_h=\{(\mu,h(\mu)):\mu\in M_{\mathrm{erg}}(X)\}\subseteq K\times\R,
\]
with the topology inherited from $K\times\R$. We would like to
choose the potentials continuously on this graph. That is, if a
sequence of ergodic measures converges weak-$*$ to an ergodic
measure and the entropies converge to the entropy of the limit,
we want the corresponding potentials to converge uniformly.%
\footnote{For the classical problem of making a continuous choice
from a family of closed convex sets, see Michael \cite{michael1956}.}

\newcommand{\freezingSelectionStatement}{%
There is a computable continuous map $S:\Gamma_h\to C(X)$ such that,
for each ergodic $\mu$, the potential $f=S(\mu,h(\mu))$ satisfies
$\int f\,d\mu=0$ and $\Eq(\beta f)=\{\mu\}$ for every $\beta\geq1$.}
\begin{mainresult}\label{measure-selection}
\freezingSelectionStatement
\end{mainresult}

In the course of proving Theorem~\ref{measure-selection} we also
obtain a computable version of a result of Jenkinson
\cite[Theorem~1]{jenkinson2006} in ergodic optimization. He showed
that for every ergodic measure $\mu$ there exists a continuous
potential for which $\mu$ is the unique maximizing measure, i.e.,
the only invariant measure maximizing the integral of the potential.%
\footnote{For a given potential one can ask what can be computed
about its maximizing measures \cite{gayral_hoyrup2026} and the
largest entropy among them \cite{burr_wolf2020}.}
Even for Lebesgue measure and the doubling map on the circle,
finding such a potential explicitly was a longstanding problem,
recently solved by Huang, Jenkinson, Li, and Zhao
\cite[Theorem~D]{huang_jenkinson_li_zhao2026}.

In Theorem~\ref{inverse-optimization} we show that if the norms of
basic potentials are computable and their maximal integrals are
uniformly computable from above, then we can choose such a potential
as a computable continuous function of $\mu$ alone. In particular,
we do not need to know $h(\mu)$.

\section{Preliminaries}\label{preliminaries}

\subsection{Thermodynamic formalism}

The set $K$ is a nonempty compact metrizable Choquet simplex, with
$M_{\mathrm{erg}}(X)$ as its extreme points \cite{moulin1985}.
Entropy is affine, and its upper semicontinuity ensures that the supremum
defining $P(f)$ is attained for every $f\in C(X)$. We write
$\nu(f)=\int f\,d\nu$ for the integral of a potential and
\[
\Max(f)=\max_{\nu\in K}\nu(f)
\]
for its \textbf{maximal integral}. A measure attaining this value is a
\textbf{maximizing measure} for $f$. Both $P$ and $\Max$ are $1$-Lipschitz in the uniform norm.
Adding a constant changes neither equilibrium states nor maximizing measures.
We normalize a potential for $\mu$ by requiring $\int f\,d\mu=0$.

\subsection{Computability}\label{computability-section}

We fix an effectively enumerated dense rational vector space $\mathcal V=(v_j)_{j\geq1}\subset C(X)$, with computable rational vector operations and a specified index for $1$. Its elements are our \textbf{basic potentials}. We assume that their norms are \textbf{computable}. An algorithm, given $j$ and $k$, approximates $\norm{v_j}$ by a rational number with error less than $2^{-k}$. These data give a computable Banach space presentation of $C(X)$. In particular, a strict norm bound $\norm{v_j}<r$ is \textbf{semidecidable}, meaning that an algorithm halts exactly when it holds.

For example, let $X\subset\mathcal A^G$ be a subshift over a finite alphabet with a decidable language of finite patterns, where $G$ is finitely generated with decidable word problem. We may take basic potentials to be restrictions of rational-valued cylinder functions. The norm of such a function is the maximum of its absolute values on the finitely many admissible patterns on its support, so these norms are computable.
Since the language is decidable, the forbidden patterns can be enumerated,
so the pressures of basic potentials are uniformly computable from above
by Hedges and Pavlov~\cite{hedges_pavlov2025}.

An \textbf{oracle} for $f\in C(X)$ is a function $\lambda:\N\to\mathcal V$ satisfying
\[
\norm{\lambda(k)-f}<2^{-k}.
\]
Basic potentials are supplied by their indices. A potential is
\textbf{computable} if it has a computable oracle. The oracles for a
measure $\mu$ and, when supplied, its entropy give rational answers
$\gamma(a,k)$ and $\kappa(k)$ satisfying
\[
\left|\gamma(a,k)-\mu(a)\right|<2^{-k}\quad(a\in\mathcal V),
\qquad |\kappa(k)-h(\mu)|<2^{-k}.
\]

A single-valued map is \textbf{computable} if an algorithm converts
any oracle for an argument into an oracle for its value. The value must
be independent of the oracle for the argument. For a multivalued
operation the algorithm may select different admissible outputs from
different oracles for the same argument. For a sequence, the algorithm
also takes the term index as input. A real-valued function is
\textbf{computable from above} if an algorithm produces rational upper
bounds decreasing to its value, with no prescribed convergence rate.
Vector operations and the norm are computable. Integration is jointly
computable and continuous in $(\mu,f)$ because replacing $f$ by a basic
potential within $\epsilon$ changes its integral by at most $\epsilon$
for every probability measure.

We fix an algorithm giving rational upper bounds $P_t(a)\downarrow P(a)$
for every basic potential $a$. We can take a positive rational upper bound
$H$ for entropy from an upper bound on $P(0)$. This also gives upper
bounds on maximal integrals. Indeed, the variational principle gives
\[
\Max(a)\leq P(sa)/s\leq \Max(a)+H/s \qquad(s=1,2,\ldots).
\]
Thus $\Max(a)=\inf_{s,t\geq1}P_t(sa)/s$. Taking running minima gives
rational upper bounds decreasing to $\Max(a)$, uniformly in $a$. For
inverse ergodic optimization these upper bounds on maximal integrals
can instead be supplied directly.

\section{Computing a freezing potential for a prescribed measure}\label{pointwise-section}

Fix an ergodic measure $\mu$. For now we want to compute one potential
that freezes on $\mu$. We will do this by recognizing open balls that
contain suitable potentials. The selection result we need is known as
\textbf{overt choice}. In a complete computable metric space, an
enumeration of the basic open balls meeting a nonempty closed set $C$
computes a point of $C$
\cite[Theorem~20 and Observation~19]{debrecht_etal2020}.

Here is how the choice works in $C(X)$. Start with any enumerated ball
$B(a,r)$. At step $n$, search for an enumerated ball $B(b,s)$ with
$s<2^{-n}$ and $\norm{b-a}+s<r$. Such a ball exists around any point of
$B(a,r)\cap C$. The strict inequalities can be recognized using the
computable norm, so we can take the first such ball found and continue
inside it. The nested balls have radii tending effectively to zero.
Their centers therefore compute a limit, and the limit belongs to $C$
because every ball meets $C$ and $C$ is closed.

It remains to obtain the enumeration. A basic ball of rational radius
$r>0$ meets $C$ precisely when $d(a,C)<r$. If we can approximate this
distance from above, we recognize the strict inequality by waiting for
an upper bound below $r$. We now identify two closed sets of potentials
to which this argument applies.

\subsection{The two sets of potentials}

For our first potential we want $\mu$ to be both an equilibrium state
and a maximizing measure, allowing ties in both cases. Write $E_\mu$
for the set of potentials with these two properties. If a competing
measure $\nu$ has more entropy, the integral at $\mu$ must exceed the
integral at $\nu$ by at least the entropy difference. If it has less
entropy, the integral at $\mu$ must still be at least as large. Thus,
writing $t_+=\max\{t,0\}$, we have
\begin{equation}\label{equilibrium-set}
\phi\in E_\mu\quad\Longleftrightarrow\quad
\mu(\phi)-\nu(\phi)\geq\bigl(h(\nu)-h(\mu)\bigr)_+\quad(\nu\in K).
\end{equation}
For $\phi\in E_\mu$, the integral difference in \eqref{equilibrium-set}
is nonnegative. Multiplying it by any $\beta\geq1$ still covers the
entropy difference, so $\mu\in\Eq(\beta\phi)$ for every $\beta\geq1$.

Our second potential will break every tie in favor of $\mu$. To obtain
a closed set from which we can choose it, we specify how large an integral
advantage we want over each competitor. Fix a computable sequence
$(u_j)_{j\geq1}$ of basic potentials dense in the closed unit ball of
$C(X)$, for instance by enumerating those certified to have norm less
than one. Define
\begin{equation}\label{coordinate-metric}
D(\mu,\nu)=\sup_{j\geq1}2^{-j}|\mu(u_j)-\nu(u_j)|.
\end{equation}
The integrals distinguish measures by density, and each term with $j>J$
is at most $2^{-J}$. Thus $D$ is a metric, and its finite maxima converge
uniformly. It is continuous in the weak-$*$ topology and, since $K$ is
compact, induces that topology on $K$. We have $D\leq1$ and
$D(\mu,\cdot)$ is convex.

Let $G_\mu$ consist of the potentials $\psi$ satisfying
\begin{equation}\label{optimizing-set}
\mu(\psi)-\nu(\psi)\geq D(\mu,\nu)\qquad(\nu\in K).
\end{equation}
Every $\psi\in G_\mu$ has $\mu$ as its unique maximizing measure, since the
right side is positive whenever $\nu\ne\mu$. Each of $E_\mu$ and $G_\mu$
is an intersection of closed affine inequalities in the potential, so
both sets are closed and convex. It remains to show that they are
nonempty and to compute upper bounds on their distances from a trial
potential.

\subsection{Distance from a trial potential}

Both \eqref{equilibrium-set} and \eqref{optimizing-set} prescribe a
lower bound on the difference $\mu(f)-\nu(f)$. Write $g(\nu)$ for such
a bound, and let
\[
Z_\mu(g)=\{f\in C(X):\mu(f)-\nu(f)\geq g(\nu)\ \text{for all }\nu\in K\}.
\]
To see what determines the distance, consider the identity action on
two points $x,y$, with target $\delta_x$. Suppose we require
$f(x)-f(y)\geq c$. If the difference falls short by $r>0$, raising $f(x)$
and lowering $f(y)$ by $r/2$ makes up the shortfall. Any smaller uniform
change leaves a shortfall. The same factor of two holds for the two sets
above.

\begin{theorem}\label{gap-distance}
Let $\mu\in K$ be ergodic, and let $g:K\to[0,\infty)$ be convex and
upper semicontinuous, with $g(\mu)=0$. Then $Z_\mu(g)$ is nonempty,
and for every $f\in C(X)$,
\begin{equation}\label{violation-distance}
2d(f,Z_\mu(g))=\max_{\nu\in K}\bigl(g(\nu)+\nu(f)-\mu(f)\bigr).
\end{equation}
\end{theorem}
\begin{proof}
Write $V(\nu)=g(\nu)+\nu(f)-\mu(f)$ for the shortfall at $\nu$ and
$\Delta=\max_K V$ for its largest value. The maximum exists by upper
semicontinuity and is nonnegative since $V(\mu)=0$. Any correction $v$
with $f+v\in Z_\mu(g)$ must satisfy
\[
V(\nu)\leq\mu(v)-\nu(v)\leq2\norm{v}\qquad(\nu\in K).
\]
Thus every correction costs at least $\Delta/2$ in the uniform norm.

For the reverse bound, we first find a continuous affine function $F$
on $K$ that dominates $V$, vanishes at $\mu$, and takes values in
$[0,\Delta]$. The function $\max\{V,0\}$ is convex and upper
semicontinuous. It lies below the function that equals zero at $\mu$
and $\Delta$ everywhere else. This upper bound is lower semicontinuous,
and it is concave because $\mu$ is extreme. Edwards' interpolation
theorem on the Choquet simplex $K$ \cite[Theorem~4]{edwards1967} gives
a continuous affine $F$ between the two bounds.

Centering the range of $F$ at zero gives the required size of the
correction. The affine function $\Delta/2-F$ has norm at most $\Delta/2$
on $K$. By Jenkinson \cite[Proposition~1]{jenkinson2006}, it is
represented on $K$ by integration against some $w\in C(X)$. Adding a
coboundary to $w$ preserves every invariant integral, so we can vary
the representative while keeping the affine function fixed. We quotient
$C(X)$ by the closed span of the coboundaries
$u-u\circ T_s$, where $u\in C(X)$ and $s\in G$. The dual of this
quotient consists of the invariant signed measures with the total
variation norm. Their positive and negative parts are invariant, so the
quotient norm of $w$ is $\sup_{\nu\in K}|\nu(w)|\leq\Delta/2$, as in
Israel and Phelps \cite[Proposition~2.1]{israel_phelps1984}. Thus for
every $\eta>0$ there is a representative $v$ of the same class satisfying
\[
\nu(v)=\Delta/2-F(\nu)\quad(\nu\in K),\qquad \norm{v}<\Delta/2+\eta.
\]
Then $\mu(v)-\nu(v)=F(\nu)\geq V(\nu)$, so $f+v\in Z_\mu(g)$.
This proves nonemptiness and gives the reverse distance bound as
$\eta\downarrow0$.
\end{proof}

We apply the theorem first with $g(\nu)=(h(\nu)-h(\mu))_+$ and then
with $g(\nu)=D(\mu,\nu)$. Both functions vanish at $\mu$. The first
is convex and upper semicontinuous because entropy is affine and upper
semicontinuous. The second is convex and continuous by
\eqref{coordinate-metric}. This proves nonemptiness in both cases.
The distance formula also tells us which quantities to approximate.

\begin{lemma}\label{distance-bounds}
For a basic potential $a$, the distance $d(a,E_\mu)$ is computable from
above given $\mu$ and $h(\mu)$. If the maximal integrals of basic
potentials are uniformly computable from above, then $d(a,G_\mu)$ is
computable from above given $\mu$ alone. For each basic $a$, the
distance is the infimum of a sequence of real-valued upper bounds,
computable uniformly in $a$ and the stage. Each bound varies
continuously with $(\mu,h(\mu))$ for
$E_\mu$, and with $\mu$ for $G_\mu$.
\end{lemma}
\begin{proof}
For $E_\mu$, taking the maximum in \eqref{violation-distance} with the
positive part expanded gives
\begin{equation}\label{equilibrium-distance}
2d(a,E_\mu)=\max\{P(a)-h(\mu),\,\Max(a)\}-\mu(a).
\end{equation}
Indeed, the largest shortfall in the free-energy inequality is
$P(a)-h(\mu)-\mu(a)$, and the largest shortfall in the integral
inequality is $\Max(a)-\mu(a)$. Replacing $P(a)$ and $\Max(a)$ by
their successive rational upper bounds and dividing by two gives upper
bounds tending to $d(a,E_\mu)$. At any fixed stage they depend on the
input only through $h(\mu)$ and $\mu(a)$.

For $G_\mu$, fix $j$ and write $w_{j,\sigma}=a+\sigma2^{-j}u_j$ for
$\sigma=\pm1$. The two signs account for the absolute value in
\eqref{coordinate-metric}. For fixed $j$, the two inequalities
$\mu(w_{j,\sigma})\geq\nu(w_{j,\sigma})$, $\sigma=\pm1$, together say
that $\mu(a)-\nu(a)\geq2^{-j}|\mu(u_j)-\nu(u_j)|$.
Taking all $j$ in \eqref{violation-distance} gives
\begin{equation}\label{maximizing-distance}
2d(a,G_\mu)=
\sup_{\substack{j\geq1\\ \sigma=\pm1}}
\bigl(\Max(w_{j,\sigma})-\mu(w_{j,\sigma})\bigr).
\end{equation}
Here the supremum over $j$ can be approximated by a finite maximum
with a known error. Keeping only $j\leq J$ changes $D$ by at most
$2^{-J}$ uniformly in $\nu$. Thus it changes the maximum shortfall in
\eqref{violation-distance}, and hence twice the distance, by at most
$2^{-J}$.

For any $J$ and approximation stage $t$, take the finite maximum in
\eqref{maximizing-distance} using the stage-$t$ upper bound for each
maximal integral. Add $2^{-J}$ for the omitted terms, then divide by
two. This gives an upper bound on $d(a,G_\mu)$ depending on $\mu$ only
through the integrals of finitely many fixed basic potentials.
With $J$ fixed, the upper estimates tend to the true maximal integrals
as $t$ increases. Taking $J$ arbitrarily large then shows that the
infimum over $J,t$ is $d(a,G_\mu)$.

All the bounds just described are computable continuous functions of the
indicated inputs. To compute either distance from above, take rational
upper approximations to its bounds at increasing precisions in parallel
and keep the running minimum.
\end{proof}

\subsection{Pointwise computation}\label{pointwise-conclusion}

We can now finish the construction for a prescribed measure. The
distance bounds allow us to recognize every basic ball meeting either
of our sets, which is exactly the information needed for overt choice.

\begin{pointwisestatement}
\pointwiseFreezingStatement
\end{pointwisestatement}
\begin{proof}
For each basic ball $B(v,r)$, wait for an upper bound from
Lemma~\ref{distance-bounds} below $r$. Running these tests in parallel
enumerates all balls meeting $E_\mu$, and the same procedure enumerates
all balls meeting $G_\mu$. Both sets are nonempty and closed, so overt
choice computes a point of each. From each potential subtract its own
$\mu$-integral to obtain normalized potentials $\phi\in E_\mu$ and
$\psi\in G_\mu$. Once we fix an algorithm that computes maximal integrals
of basic potentials from above, computing $\psi$ requires only the
oracle for $\mu$.

For any normalized $\phi\in E_\mu$ and $\psi\in G_\mu$, let $f=\phi+\psi$.
For $\beta\geq1$, $\mu$ is an equilibrium state of $\beta\phi$ by
\eqref{equilibrium-set}. By \eqref{optimizing-set}, adding $\beta\psi$
increases the free-energy advantage of $\mu$ over $\nu$ by at least
$\beta D(\mu,\nu)$. Thus
\begin{equation}\label{freezing-gap}
 h(\mu)+\beta\mu(f)-h(\nu)-\beta\nu(f)\geq\beta D(\mu,\nu)
 \qquad(\nu\in K,\ \beta\geq1).
\end{equation}
The lower bound is positive whenever $\nu\ne\mu$, so $\mu$ is the
unique equilibrium state of $\beta f$. Since $\mu(f)=0$, we also have
$P(\beta f)=h(\mu)$. Taking the sum of the two potentials computed
above gives the required $f$.
\end{proof}

\section{A computable selection of equilibrium potentials}
\label{equilibrium-map-section}

The search in Section~\ref{pointwise-conclusion} computes a potential in
$E_\mu$ for every input pair $(\mu,h(\mu))$. A test for a ball that
misses $E_\mu$ runs forever, so the search tests many balls in parallel.
If two disjoint balls meet $E_\mu$, different oracles for the same pair
can certify them in a different order. Each subsequent choice stays
inside the first ball chosen. We now want the chosen potential itself
to depend only on the pair.

\begin{theorem}\label{attainability}
There is a computable continuous map $A:\Gamma_h\to C(X)$ such that, for
every ergodic $\mu$, the potential $A_\mu=A(\mu,h(\mu))$ satisfies
\[
\mu(A_\mu)=\Max(A_\mu)=0,\qquad \mu\in\Eq(\beta A_\mu)
\quad(\beta\geq1).
\]
\end{theorem}

\begin{proof}
At each step we want to halve our bound on the distance to $E_\mu$
while staying close to the previous approximation. If several trial
potentials meet these two requirements, so does any convex average of
them, since $E_\mu$ is convex. We fix the order of the trial potentials in
advance and choose their weights continuously from the input. Two oracles
for the same input may find different stopping indices, but both give
the same average.

For $x=(\mu,h(\mu))$ and each basic potential $a$,
Lemma~\ref{distance-bounds} gives computable continuous upper bounds
$b_t(x,a)$ with $\inf_t b_t(x,a)=d(a,E_\mu)$.

We start at $q_0=0$. By \eqref{equilibrium-distance}, we know
$d(0,E_\mu)\leq H/2$ for every $\mu$. Set $\epsilon_0=H/2$ and
$\epsilon_{n+1}=\epsilon_n/2$, using the positive rational entropy
bound fixed above. Suppose that $q_n$ is a computable continuous
function of $x$ and that $d(q_n,E_\mu)\leq\epsilon_n$. We want to cut
this distance bound in half while moving at most $2\epsilon_n$ from
$q_n$. Controlling how far we move will give a rate of convergence
for the sequence.

A basic potential $a$ meets both requirements if, for some $t$,
\begin{equation}\label{equilibrium-step-tests}
\norm{a-q_n}<2\epsilon_n,\qquad b_t(x,a)<\epsilon_{n+1}.
\end{equation}
To see that there is such a pair, choose $z\in E_\mu$ with
$\norm{z-q_n}<3\epsilon_n/2$, then a basic $a$ with
$\norm{a-z}<\epsilon_n/2$. This gives the first inequality and
$d(a,E_\mu)<\epsilon_{n+1}$. Since the infimum of the upper bounds
is the distance, some $t$ gives the second inequality as well.

Any finite convex average of potentials satisfying
\eqref{equilibrium-step-tests} stays in $B(q_n,2\epsilon_n)$.
For each of these potentials $a$, there is a point $z_a\in E_\mu$ within
$\epsilon_{n+1}$ of $a$. Taking the same average of the $z_a$'s gives a
point of $E_\mu$ within $\epsilon_{n+1}$ of the average of the potentials.

To determine the weights, consider how close each inequality is to
equality. For a pair $(a,t)$, put
\[
m(a,t)=\max\!\left\{0,\min\!\left\{2\epsilon_n-\norm{a-q_n},\,
                       \epsilon_{n+1}-b_t(x,a)\right\}\right\}.
\]
This is the smaller of the two margins when both tests pass, and zero
when either fails. We use it as an upper bound on the weight assigned
at each occurrence of the pair. Thus, as $x$ varies and either margin
tends to zero, the weight at that occurrence tends to zero with it.

The weights must add to one, and all we know so far is that some pair
has positive margin. We therefore fix a computable list $(a_i,t_i)$ in
which each pair occurs infinitely often, and write $m_i=m(a_i,t_i)$.
At this $x$, a pair with margin $m>0$ contributes $m$ to the sum of
the margins each time it occurs. We can therefore find an $N$ with
$\sum_{i=1}^N m_i>1$ by testing these strict inequalities in parallel.

In list order, give each occurrence as much of $m_i$ as is still needed
to bring the total to one. Thus
\[
\lambda_i=\min\!\left\{m_i,\,1-\sum_{k<i}\lambda_k\right\},
\qquad
q_{n+1}=\sum_{i=1}^N\lambda_i a_i.
\]
By index $N$ the weights sum to one, so every later weight is zero.
Any $N$ found by the search gives exactly the same average. The weights
are computable continuous functions of $x$, and the strict inequality
$\sum_{i=1}^N m_i>1$ persists on a neighborhood of $x$. There the same
finite sum gives $q_{n+1}$. Hence $q_{n+1}$ is computable and
continuous, with
\[
\norm{q_{n+1}-q_n}\leq 2\epsilon_n,\qquad
d(q_{n+1},E_\mu)\leq\epsilon_{n+1}.
\]
It follows that the $q_n$ converge in norm to a potential $q(x)$ with
$\norm{q(x)-q_n}\leq\sum_{k=n}^{\infty}2\epsilon_k=4\epsilon_n$.
This bound gives a computable rate independent of $x$, so the limit is
computable and continuous on $\Gamma_h$. It belongs to $E_\mu$ because
$E_\mu$ is closed and $d(q_n,E_\mu)\to0$. Subtracting the constant
$\mu(q(x))$ gives $A(x)$ with the stated normalization and preserves
all the integral differences defining $E_\mu$.
\end{proof}

\Needspace{9\baselineskip}
We record the part of this construction that we will use again for the
maximizing potential.

\begin{corollary}\label{selection-principle}
Let $C_y\subset C(X)$ be a nonempty closed convex set for each parameter
$y$ in a space with given input oracles. Suppose there is a fixed
positive rational $R$ with $d(0,C_y)\leq R$. If for every basic $a$ the
distance $d(a,C_y)$ is the infimum of upper bounds that are continuous
in $y$ and computable from $y$ uniformly in $a$ and the bound index,
then there is a computable continuous choice $q(y)\in C_y$.
\end{corollary}
\begin{proof}
Use the preceding construction with $C_y$ in place of $E_\mu$ and
$\epsilon_0=R$. The two tests, their weights, and the limit use only
the stated properties of $C_y$ and its distance bounds.
\end{proof}

\section{The maximizing potential and the freezing map}\label{maximizing-map-section}

In the pointwise construction we could choose the maximizing potential
using the measure alone. We now make that choice a function of $\mu$.
The averaging argument of Section~\ref{equilibrium-map-section} applies
again. This time the distance bounds involve only the integrals of the
signed perturbations in \eqref{maximizing-distance} and their maximal
integrals.

\begin{theorem}\label{inverse-optimization}
For the given action and presentation of $C(X)$, assume that the norms
of basic potentials are computable and that their maximal integrals are
uniformly computable from above. There is a computable continuous map
$U:M_{\mathrm{erg}}(X)\to C(X)$, with the weak-$*$ topology on its
domain, such that $U_\mu=U(\mu)$ satisfies
\begin{equation}\label{optimizing-gap}
 \mu(U_\mu)=0,\qquad \mu(U_\mu)-\nu(U_\mu)\geq D(\mu,\nu)
 \qquad(\nu\in K).
\end{equation}
In particular, $\mu$ is the unique maximizing measure of $U_\mu$.
\end{theorem}
\begin{proof}
We apply Corollary~\ref{selection-principle} with parameter $\mu$ and
set $G_\mu$. These sets are nonempty, closed, and convex. Since
$D\leq1$, the distance formula at the zero potential gives
$d(0,G_\mu)\leq1/2$ for every $\mu$.

Lemma~\ref{distance-bounds} supplies the required upper bounds on
$d(a,G_\mu)$ using $\mu$ alone. The corollary therefore gives a
computable continuous choice in $G_\mu$.
Subtracting its $\mu$-integral gives the normalization in
\eqref{optimizing-gap} and preserves the integral advantage.
\end{proof}

We now apply the estimate from the proof of
Theorem~\ref{pointwise-freezing} to the two potentials just constructed.

\begin{mapstatement}
\freezingSelectionStatement
\end{mapstatement}
\begin{proof}
For $x=(\mu,h(\mu))$, set $S(x)=A(x)+U(\mu)$. Projection from $x$ to
$\mu$ and addition in $C(X)$ are computable and continuous, so $S$ is
computable and continuous. Theorem~\ref{attainability} gives
$A(x)\in E_\mu$, and Theorem~\ref{inverse-optimization} gives
$U(\mu)\in G_\mu$. Both are normalized at $\mu$, so their sum is
normalized as well. By \eqref{freezing-gap}, $\mu$ is the unique
equilibrium state of $\beta S(x)$ for every $\beta\geq1$.
\end{proof}

\begin{remark}
One can also choose a freezing potential directly from $Z_\mu(g)$ with
$g(\nu)=D(\mu,\nu)+(h(\nu)-h(\mu))_+$. Every potential in this set
satisfies \eqref{freezing-gap}. By \eqref{violation-distance},
the distance from a basic $a$ to this set is the supremum of
$d(a\pm 2^{-j}u_j,E_\mu)$ over $j$ and both signs. Truncating at
$j\leq J$ changes twice the distance by at most $2^{-J}$, as in
\eqref{maximizing-distance}, and $d(0,Z_\mu(g))\leq(H+1)/2$.
Thus Corollary~\ref{selection-principle} gives a freezing map after
normalization.
\end{remark}

\section*{Acknowledgments}
The author would like to thank Jean-René Chazottes for his helpful correspondence and for bringing several relevant references to the author's attention. The author used OpenAI Codex to help locate related literature, develop the mathematical arguments, and draft and revise the exposition. The author reviewed, validated and critically assessed all AI-assisted outputs and takes full responsibility for the content of the manuscript.

\bibliographystyle{plain}
\bibliography{computing_equilibrium_potentials_from_invariant_measures}
\end{document}